\documentclass[11pt,reqno]{amsart}
\usepackage[T1]{fontenc}
\usepackage{amsmath,amssymb,amsthm,mathtools,booktabs,array,microtype,xcolor}
\usepackage[margin=1.05in]{geometry}
\usepackage[colorlinks=true,linkcolor=blue!45!black,citecolor=blue!45!black,urlcolor=blue!50!black]{hyperref}
\hypersetup{pdftitle={Native Halo Endpoints for Homothecy-Invariant Differentiation Bases},pdfauthor={Fengyou Sun},pdfsubject={Research draft: native endpoints and dimensional transfer}}
\newtheorem{theorem}{Theorem}[section]
\newtheorem{lemma}[theorem]{Lemma}
\newtheorem{proposition}[theorem]{Proposition}
\newtheorem{corollary}[theorem]{Corollary}
\theoremstyle{definition}
\newtheorem{definition}[theorem]{Definition}
\theoremstyle{remark}
\newtheorem{remark}[theorem]{Remark}
\newcommand{\B}{\mathcal B}
\newcommand{\F}{\mathcal F}
\newcommand{\Q}{\mathcal Q}
\newcommand{\R}{\mathbb R}
\newcommand{\ind}{\mathbf 1}
\newcommand{\avg}{\operatorname{avg}}
\newcommand{\diam}{\operatorname{diam}}
\newcommand{\logp}{\log^+}
\newcommand{\E}{\mathcal E}
\title{Beyond the Halo Conjecture: Structure and Extensions}
\author{Fengyou Sun}
\date{December 13, 2026 --- research draft}
\begin{document}
\begin{abstract}
We investigate native differentiation endpoints for homothecy-invariant Busemann--Feller density bases, independently of the validity of any proposed counterexample to the Halo Conjecture. A finite-configuration formulation identifies the endpoint with uniform complementary energy of probability mixtures of normalized Lebesgue restrictions. An integrated Tauberian envelope constructs a single mixture controlling all mass scales, and a cumulative overflow identity distinguishes restricted from full weak type at critical powers. We prove a residual-divergence alternative, including a necessary doubling condition on the native halo. Geometric comparison and ordinal scale selection yield stable certification for uniformly filled nonconvex perturbations of sparse block families. Finally, we establish dimensional lifting at power endpoints and a general analytic inner-exhaustion transfer. Applied conditionally to Goel's recent claimed planar counterexamples, the latter yields counterexamples with real-analytic topological-ball prototypes in all higher dimensions and preserves the sharp rearrangement-invariant differentiation threshold. The conditional application does not verify or reproduce the random construction in Goel's preprint.
\end{abstract}
\maketitle

\section{Introduction and scope}
The Halo Conjecture of de Guzm\'an \cite{deguzman} asks whether the growth of indicator halos determines the corresponding differentiation class. We use its homothecy-invariant Busemann--Feller (BF) formulation, as discussed in \cite{hagelstein}. A recent preprint of Goel \cite{goel} claims counterexamples with power halos in dimensions one and two, including real-analytic Jordan domains in the plane. Its proof uses a specialized random construction, tree capacities and high-order product estimates. The purpose of the present article is different: to develop structural endpoint and transfer results for general bases, and to isolate implications of the proposed construction that do not require repeating it. The claimed disproof is used only as an explicit hypothesis in the final application.

The distinction between a restricted estimate and a full weak-type estimate is classical; see, for example, \cite{rubio,soria,berezhnoi}. Recent work of Hagelstein, Nazarov and Radillo-Murguia \cite{hnr} characterizes full weak Young-function estimates through covering conditions. Our finite-dimensional formulation instead keeps the entire convex set of genuine normalized averaging measures and uses its complementary energy, a native concentration envelope and an overflow profile. The elementary minimax and majorization arguments are not claimed as new general principles. Likewise, rare rectangular bases have been extensively studied, particularly in \cite{hos}; our scale-selection argument is included to give an explicit coherent lower profile and a transfer to nonconvex geometries, not as a claim of priority for sharp rectangular estimates.

The article has three connected themes. Sections 2--4 develop a finite-configuration characterization, a simultaneous restricted certificate and a positive/negative endpoint alternative. Section 5 gives geometric certification and its stability under nonconvex deformation. Sections 6--7 give dimensional transfer and analytic regularization, culminating in a conditional consequence for the higher-dimensional question in \cite[Section 11]{goel}. Section 8 records the resulting adaptive classification procedure, and Section 9 gives a countable coding and absoluteness consequence. All structural results, including the countable coding, are proved without using Goel's proposed disproof; only the application to his particular claimed counterexamples is conditional. The manuscript comparison is with the supplied source v1.01; no assertion of absolute novelty relative to all prior literature is made.

\section{Native gauges and finite configurations}
A basis $\B$ is a nonempty family of bounded open subsets of $\R^n$ of positive measure, closed under all translations and positive dilations, with every $x\in R\in\B$ allowed to use $R$. Write
\[
 M_\B f(x)=\sup_{x\in R\in\B}\frac1{|R|}\int_R |f|,
 \qquad C_\B(\alpha)=\sup_{0<|E|<\infty}
 \frac{|\{M_\B\ind_E>\alpha\}|}{|E|}.
\]
The truncated operator $M_{\B,\delta}$ restricts the supremum to $\diam R<\delta$. We assume density admissibility, equivalently $C_\B(\alpha)<\infty$ for every $0<\alpha<1$ (the classical BF Tauberian criterion, see \cite{deguzman,hagelstein}). Define the native gauge
\[
 \Phi(t)=\begin{cases}t,&0\le t\le1,\\ C_\B(1/t),&t>1.\end{cases}
\]
Native certification means differentiation of every measurable $f$ with $\int\Phi(|f|)<\infty$. All the positive assertions also hold locally, by restriction to bounded cubes. A gauge is doubling if $\Phi(2t)\le D\Phi(t)$ for all $t>0$. We use $A\lesssim B$ for an inequality with a constant independent of the configuration or refinement depth under discussion.

\begin{lemma}[A universal countable reduction]\label{lem:countable}
Every such family $\B$ has a countably generated homothecy-invariant BF subfamily $\B_0\subset\B$ with the same maximal operators, including all strict diameter truncations, on every locally integrable function. The suprema and infima of signed averages are likewise unchanged. In particular, $C_{\B_0}=C_\B$, and native differentiation is equivalent for the two families.
\end{lemma}
\begin{proof}
For each positive integer $N$, rational open ball $Q_0$, and positive rational $d$, consider the subcollection of regions contained in $(-N,N)^n$, containing $Q_0$, and having diameter less than $d$. Its indicators form a subset of the separable metric space $L^1((-N,N)^n)$, so choose a countable dense subcollection of indicators, with one actual region representing each selected indicator. Take all these countably many selected regions and their complete homothecy orbits. For any $x\in R\in\B$ and cutoff $\delta>\diam R$, choose $N,Q_0,d$ with $x\in Q_0\subset R\subset(-N,N)^n$ and $\diam R<d<\delta$. There are selected regions containing $x$, within the same cutoff, whose symmetric differences with $R$ have measures tending to zero. Absolute continuity of integration of any locally integrable function on the containing cube implies convergence of their averages to that over $R$. Taking upper or lower extrema proves the assertions. For a countably generated family, rational translations and positive rational dilations suffice to compute these extrema as well, by continuity in measure of the corresponding copies and openness at the fixed anchor. Thus fiberwise maximal operators used below are jointly measurable: on fibers with locally integrable inputs they are countable suprema of measurable averaging functions.
\end{proof}

For a finite nonempty $\F=\{R_i\}_{i=1}^N\subset\B$, put
\[
 U=\bigcup_i R_i,\quad d\mu=|U|^{-1}\ind_U dx,\quad
 g_i=\frac{|U|}{|R_i|}\ind_{R_i},\quad
 g_\pi=\sum_i\pi_i g_i,\quad \pi\in\Delta_N.
\]
Here $\Delta_N$ is the probability simplex. Every $g_\pi$ has integral one with respect to $\mu$. Its probability distribution is a mixture of the actual uniform-volume averaging laws. The finite Boolean incidence partition of $U$ into atoms on which all $\ind_{R_i}$ are constant will be used repeatedly. Lebesgue measure is nonatomic, so for every $0\le f\le1$ one can choose a measurable $E\subset U$ with $\int_A f\,dx=|E\cap A|$ on every atom $A$. This preserves all averaging integrals.

\begin{lemma}[Purification and native growth]\label{lem:purify}
The function $\Phi(t)/t$ is nondecreasing for $t>0$. If $0\le f\le T$ and $0<\lambda<T$, then
\begin{equation}\label{eq:bounded}
 |\{M_\B f>\lambda\}|\le \frac{\Phi(T/\lambda)}{T}\int f.
\end{equation}
In particular, $\Phi(t)\ge t$ and $\Phi$ is lower semicontinuous.
\end{lemma}
\begin{proof}
For $1<t_1<t_2$, take a finite collection of regions whose averages of $\ind_E$ exceed $1/t_1$. On each incidence atom, select the fraction $t_1/t_2$ of its intersection with $E$. The new testing set has that fraction of the old volume in $U$ and its averages exceed $1/t_2$. Exhausting the open halo by finite unions gives $\Phi(t_2)\ge (t_2/t_1)\Phi(t_1)$. The bound $\Phi(t)\ge t$ for $t>1$ follows by placing a subset of measure just greater than $|R|/t$ in one region $R$. This also handles $t_1\le1$. To prove \eqref{eq:bounded}, choose finitely many regions activated by $f$ at $\lambda$, and purify $f/T$ on their union. The resulting set has measure $T^{-1}\int_U f$ and activates every region at $\lambda/T$. Exhaustion proves the claim. For $t>1$, continuity from below of strict superlevel sets as $t_j\uparrow t$ gives left continuity of $\Phi$ (take the supremum over $E$). Monotonicity and the definition at one imply lower semicontinuity everywhere.
\end{proof}

For a finite convex increasing function $G:[0,\infty)\to[0,\infty)$ with $G(0)=0$, let $G^*(v)=\sup_{t\ge0}(vt-G(t))$. Define
\begin{equation}\label{eq:energy}
 \E_G(\F,a)=\min_{\pi\in\Delta_N}\int_U G^*(a g_\pi)\,d\mu,\qquad a>0.
\end{equation}
The minimum exists by lower semicontinuity, possibly with value infinity.

\begin{theorem}[Exact complementary-energy criterion]\label{thm:energy}
For every finite configuration,
\begin{equation}\label{eq:duality}
 \E_G(\F,a)=\sup_{f\ge0}\left(a\min_i\int f g_i\,d\mu-\int G(f)\,d\mu\right),
\end{equation}
where it suffices to use bounded atomwise constant $f$. If $G$ is doubling, the following are equivalent:
\begin{enumerate}
\item $|\{M_\B f>\lambda\}|\le A\int G(|f|/\lambda)$ for all $f,\lambda>0$;
\item some $a>0$ satisfies $\sup_{\F}\E_G(\F,a)\le a/2$.
\end{enumerate}
\end{theorem}
\begin{proof}
Conditional expectation on the incidence partition preserves the linear terms and decreases the convex cost. Conjugacy gives the supremum for fixed $\pi$; finite-dimensional minimax interchanges the compact simplex minimum with the supremum over nonnegative atom values (the objective is continuous and affine in $\pi$, concave in $f$). This proves \eqref{eq:duality}, also in the extended-real case.

If (2) holds, take finitely many regions activated by $|f|/\lambda$. For their minimizing mixture Young's inequality gives
\[
 a< a\int (|f|/\lambda)g_\pi\,d\mu
 \le |U|^{-1}\int_U G(|f|/\lambda)+a/2.
\]
Exhaustion yields (1). Conversely, set $b=\min_i\int f g_i\,d\mu$ for bounded nonnegative $f$ on $U$, extended by zero. If $b>1/2$, put $h=f/(2b)$. Every region has average at least $1/2$ of $h$. Applying (1) at $1/4$ and using doubling twice gives $\int G(h)\,d\mu\ge c>0$ uniformly. By convexity $\int G(f)\,d\mu\ge2bc$. For $a\le2c$ the objective in \eqref{eq:duality} is nonpositive when $b>1/2$ and at most $a/2$ otherwise.
\end{proof}

If $\Phi$ is doubling, Lemma \ref{lem:purify} gives the finite convex representative
\begin{equation}\label{eq:convex}
 G_\Phi(t)=\int_0^t\frac{\Phi(u)}u\,du,
 \qquad (\log2)\Phi(t/2)\le G_\Phi(t)\le\Phi(t).
\end{equation}
Thus $G_\Phi\asymp\Phi$ and $G_\Phi$ is itself doubling. The endpoint criterion in Theorem \ref{thm:energy} is then expressed entirely through the native indicator gauge. The differentiation equivalence, including necessity of doubling, is proved in Section 4.

\section{Simultaneous restricted certificates and critical overflow}
\begin{theorem}[Integrated Tauberian envelope]\label{thm:envelope}
Define the increasing concave function
\[
 J(s)=\int_0^1\min\{1,s C_\B(\alpha)\}\,d\alpha,\quad 0\le s\le1.
\]
For every finite configuration there is one probability mixture, independent of $s$, such that
\begin{equation}\label{eq:lorenz}
 \int_0^s g_\pi^*(u)\,du\le J(s)\qquad(0\le s\le1),
\end{equation}
where rearrangement is relative to $\mu$.
\end{theorem}
\begin{proof}
The function $J$ is continuous by dominated convergence, concave by the integrand formula, and has $J(0)=0,J(1)=1$. For $E\subset U$, layer cake gives $\int_U M_\B\ind_E\,d\mu\le J(\mu(E))$. Sublinearity and the same representation give, for nonnegative bounded $f$ on $U$,
\begin{equation}\label{eq:layer}
 \min_i\int f g_i\,d\mu\le\int_U M_\B f\,d\mu\le\int_0^\infty J(\mu\{f>t\})\,dt.
\end{equation}
On the incidence atoms $A_j$, write $q_j=\mu(A_j)>0$. Define a compact convex probability polytope
\[
 K=\{y\ge0:\ \sum_j y_j=1,\ \sum_{j\in S}y_j\le J(\sum_{j\in S}q_j)\ \forall S\}.
\]
For a vector $f$ in decreasing order, put $s_j=\sum_{i\le j}q_i$ in that order. The vector with coordinates $J(s_j)-J(s_{j-1})$ belongs to $K$: concavity makes the increment over each interval of length $q_j$ no larger than the increment obtained by moving the selected intervals consecutively to the left. Summation by parts then shows that the support function of $K$ at $f\ge0$ is precisely the last expression in \eqref{eq:layer}. Let $P$ be the convex hull of the incidence probability vectors $(\int_{A_j}g_i\,d\mu)_j$. By \eqref{eq:layer}, $\min_{x\in P}\langle f,x\rangle\le\max_{y\in K}\langle f,y\rangle$. Adding a constant to all coordinates extends this to every real $f$. Strict separation implies $P\cap K\ne\varnothing$. A mixture represented by a point of the intersection satisfies the Lorenz bound at the breakpoints given by its atom densities in decreasing order. Between breakpoints its Lorenz curve is linear, and concavity of $J$ proves \eqref{eq:lorenz}.
\end{proof}

For $p>1$ write $r=p/(p-1)$. The restricted endpoint yields weak complementary control; the full endpoint yields strong complementary control. The following formulates this distinction as a uniform reconstruction condition.
\begin{corollary}[Critical power certificates]\label{cor:power}
The bound $C_\B(\alpha)\lesssim\alpha^{-p}$ holds if and only if
\[\sup_\F\min_\pi\|g_\pi\|_{L^{r,\infty}(\mu)}<\infty.\]
The full weak $(p,p)$ inequality holds if and only if the analogous bound with $L^r(\mu)$ holds. The weak quasi-norm here is $\sup_{0<s<1}s^{1/r}g^*(s)$; a minimum exists on the finite simplex, or equivalently one may use an infimum.
\end{corollary}
\begin{proof}
If $C_\B(\alpha)\le A\alpha^{-p}$, split the integral defining $J$ at $(As)^{1/p}$ when $As<1$. This gives $J(s)\le r(As)^{1/p}$. Thus \eqref{eq:lorenz} implies $g_\pi^*(s)\lesssim s^{-1/r}$. Conversely, such a mixture satisfies $\int_Eg_\pi\,d\mu\lesssim\mu(E)^{1/p}$. Apply this to a set activating all regions and exhaust the halo. For the strong assertion use Theorem \ref{thm:energy} with $G(t)=t^p$, for which $G^*(v)$ is a positive constant times $v^r$; equivalently use H\"older's inequality and finite-dimensional minimax.
\end{proof}

For a mixture $g$ define its overflow $O_g(H)=\int(g-H)_+\,d\mu$. Define also the restricted configuration response
\[
 R_\F(s)=\sup_{E\subset U,\ \mu(E)\le s}\min_i\int_Eg_i\,d\mu.
\]
\begin{proposition}[Overflow duality and cumulative debt]\label{prop:overflow}
For all $H\ge0$ and $r>1$,
\begin{align}
 \min_\pi O_{g_\pi}(H)&=\max_{0\le s\le1}(R_\F(s)-Hs),\label{eq:overflowdual}\\
 \int g^r\,d\mu&=r(r-1)\int_0^\infty H^{r-2} O_g(H)\,dH.\label{eq:overflowint}
\end{align}
For $\int g\,d\mu=1$ the latter is comparable, with constants depending on $r$, to
\begin{equation}\label{eq:debt}
 1+\sum_{j=0}^\infty 2^{j(r-1)}O_g(2^j).
\end{equation}
\end{proposition}
\begin{proof}
Use $O_g(H)=\max_{0\le f\le1}\int f(g-H)\,d\mu$ and minimax on the atomized compact domains. Purification turns $f$ into a set. Optimizing its volume proves \eqref{eq:overflowdual}: for any maximizing set take $s=\mu(E)$, and for a set of mass at most $s$ the penalized value is no smaller than the same expression with penalty $Hs$. For \eqref{eq:overflowint}, integrate $H^{r-2}(t-H)$ over $[0,t]$ and use Tonelli. Monotonicity of $O_g$ gives dyadic comparability on $[1,\infty)$ by an index shift; the part below one is bounded, and Jensen gives $\int g^r\ge1$.
\end{proof}

In particular, if $\Phi(t)\asymp t^p$ for $t\ge1$, define the finite-stage debt
\[
 D_J(\F)=\min_\pi\left[1+\sum_{j=0}^{J}2^{j(r-1)}O_{g_\pi}(2^j)\right].
\]
Then restricted control guarantees $D_J(\F)\lesssim 1+J$, whereas full weak type is equivalent to $\sup_{J,\F}D_J(\F)<\infty$. For necessity use Corollary \ref{cor:power}; for sufficiency fix $\F$, extract a convergent subsequence of minimizing mixtures, pass to every finite partial sum by continuity and then to the infinite sum. The uniform constant is unchanged. This is an exact diagonal test, not an assertion that the debt must stay bounded. It also shows why minimizing separate overflow terms need not minimize their sum.

\section{Native doubling and a residual-divergence alternative}
We next give a necessity result for arbitrary native gauges, including gauges not assumed convex. The argument uses translation and homothecy invariance essentially.
\begin{lemma}[Small-cost flooding]\label{lem:flood}
Let $\Psi$ be a finite increasing gauge with $\Psi(t)\ge t$ and $\Psi(0)=0$. Suppose at a fixed $\lambda>0$ the ratios
\[
 |\{M_\B f>\lambda\}|/\int\Psi(f)
\]
are unbounded for bounded, compactly supported nonnegative $f$. Let $Q=(0,1)^n$ and $D=(-1,2)^n$. For every $\delta,\eta,\zeta>0$ with $\zeta<1$, there exists a bounded nonnegative $v$ supported in $D$ with $\int_D\Psi(v)<\eta$ and
\[|\{x\in Q:M_{\B,\delta}v(x)>\lambda\}|>1-\zeta.\]
\end{lemma}
\begin{proof}
Choose a witness and a finite union of activating regions with arbitrarily small cost-to-union ratio. Restrict the witness to the union, and scale and translate the finite configuration into the interior of a unit cube. Extend periodically. If the union has volume $h>0$ in a period and the witness cost per period is $c$, the ratio $c/h$ is arbitrarily small. Independently translate the configuration on the unit torus $N=\lceil h^{-1}\log(2/\zeta)\rceil$ times. The expected uncovered fraction is at most $(1-h)^N\le\zeta/2$. Some choice covers more than $1-\zeta$. The maximum of the translated witnesses costs at most $Nc\le (1+\log(2/\zeta))c/h$ per period. Rescale to period $1/L$ for a large integer $L$ and restrict to $D$. Since $D$ consists of an integer number of periods, its cost is $3^n$ times the cost per unit volume. Every periodic activating copy meeting $Q$ lies in $D$ for sufficiently large $L$, and its diameter is below $\delta$. The ratio can initially be chosen to make the cost less than $\eta$.
\end{proof}

\begin{theorem}[Native endpoint characterization and residual failure]\label{thm:alternative}
For a homothecy-invariant BF density basis, native certification is equivalent to the conjunction of the following:
\begin{enumerate}
\item the native gauge $\Phi$ is doubling;
\item $\sup_\F\E_{G_\Phi}(\F,a)\le a/2$ for some $a>0$, where $G_\Phi$ is given by \eqref{eq:convex}.
\end{enumerate}
More precisely, fix $\varepsilon>0$ and consider the complete metric space
\[X_\varepsilon=\{f\in L^1(D): f\ge0,\ \int_D\Phi(f)\le\varepsilon\}\]
with the relative $L^1$ metric and extension by zero outside $D$.
If $\Phi$ is doubling but (2) fails, a dense $G_\delta$ subset satisfies $\lim_{\delta\downarrow0}M_{\B,\delta}f=\infty$ almost everywhere on $Q$. If $\Phi$ is not doubling, a dense $G_\delta$ subset satisfies $\lim_{\delta\downarrow0}M_{\B,\delta}f\ge1$ almost everywhere on $Q$. In the latter case, if $\varepsilon<1$, differentiation fails on a set of measure at least $1-\varepsilon$.
\end{theorem}
\begin{proof}
First, if both conditions hold, Theorem \ref{thm:energy} and \eqref{eq:convex} give the full weak native modular inequality. Continuous compactly supported functions are differentiated since diameters tend to zero. For an integrable $f$ in the native class, truncate $f$ in magnitude and to large bounded cubes; its discarded part has native modular tending to zero. At any fixed activation threshold the modular of the discarded part after division by that threshold tends to zero by doubling. Approximate the bounded truncation by bounded continuous compactly supported functions in $L^1$, preserving a common amplitude bound. Lemma \ref{lem:purify} controls the maximal error, and Chebyshev controls the pointwise error. The usual oscillation inequality then gives differentiation. The same proof handles signed functions by absolute error estimates.

For the converse, first suppose doubling holds and (2) fails. By Theorem \ref{thm:energy}, the full weak $G_\Phi$ inequality fails. Comparability with $\Phi$ and homogeneity imply unbounded ratios at threshold one. By monotone truncation in amplitude and support, strict superlevel sets increase to the original halo, so bounded compact witnesses suffice. Multiplication by any fixed $\lambda>0$ has at most a fixed modular cost factor by doubling and monotonicity. Hence the unbounded ratios hold at every $\lambda>0$.

If doubling fails, for each $b>1$ the ratios $\Phi(bt)/\Phi(t)$ are unbounded: a bound for one $b$ would iterate to a doubling bound. Since $\Phi$ is finite and increasing, unboundedness occurs at arbitrarily large $t$. For $0<\lambda<1$ the bounded tests $t\ind_E$ give, on taking the supremum over $E$, the ratio $\Phi(t/\lambda)/\Phi(t)$. Bounded testing sets suffice by monotone exhaustion. Thus flooding holds at every fixed $\lambda<1$ without any amplitude rescaling assumption on the gauge.

In both cases $X_\varepsilon$ is closed in $L^1$ by lower semicontinuity (Lemma \ref{lem:purify}) and Fatou's lemma. For fixed $\lambda>0$ where flooding holds, and integer $k\ge2$, consider
\[
 \mathcal U_{\lambda,k}=\{f\in X_\varepsilon: |\{x\in Q:M_{\B,1/k}f(x)>\lambda\}|>1-1/k\}.
\]
It is relatively open: each averaging functional on a fixed region is continuous in $L^1$, the supremum is lower semicontinuous in $f$ at each point, and Fatou's lemma applies to the indicators of strict superlevel sets. To see density, fix $f$ and replace it by $(1-b)f$ for small $b>0$. Lemma \ref{lem:purify} gives modular at most $(1-b)\varepsilon$. Use Lemma \ref{lem:flood} to find $v$ costing less than $b\varepsilon$ that covers more than $1-1/k$ of $Q$. Then $h=\max((1-b)f,v)$ is in $X_\varepsilon\cap\mathcal U_{\lambda,k}$, with $\|h-f\|_1\le b\|f\|_1+\|v\|_1$. The cost of $v$ can be arbitrarily small. This proves density.

Intersect over $k$ and positive integer thresholds in the doubling case, and over $k$ and thresholds $1-1/l$ ($l\ge2$) in the non-doubling case. Baire's theorem gives a dense $G_\delta$. For each fixed scale $1/k_0$ the halo contains all those at $1/k$ with $k\ge k_0$, whose volumes approach one. Intersecting the resulting full-measure sets gives the asserted small-scale limits. In the non-doubling case $|\{f\ge1\}\cap Q|\le\int_D f\le\varepsilon$, so differentiation fails on the claimed set. For $\varepsilon<1$, either failure branch therefore contradicts native certification.
\end{proof}

The theorem does not assert that a non-doubling native gauge can be realized by a density basis. It identifies what such a realization would entail. The residual assertion is in the relative modular ball with the $L^1$ metric, not in the unrestricted $L^1$ topology.

\section{Geometric certification and coherent scale selection}
\subsection{Uniform filling rather than convex interiors}
Write $\mathcal O(R)$ for the full homothecy orbit of a region. The next comparison is useful for nonconvex regions whose connected components may become arbitrarily small.
\begin{theorem}[Two-sided uniform filling comparison]\label{thm:fill}
If $R\subset P$, where $P$ is an open parallelepiped and $|R|\ge\eta|P|$ with $\eta>0$, then
\[
 c_{n,\eta}M_{\mathcal O(P)}f\le M_{\mathcal O(R)}f\le\eta^{-1}M_{\mathcal O(P)}f
\]
for every nonnegative locally integrable $f$. The constants are independent of the eccentricity of $P$ and of the topology of $R$.
\end{theorem}
\begin{proof}
The upper bound is containment. Apply a common affine normalization to make $P=(0,1)^n$. Put $h(v)=|R\cap(R-v)|/|R|$. For a unit vector $e$ and $0<s\le\sqrt n$, divide the fibers parallel to $e$ into intervals of length $s$. The pairs of points in the same fiber interval contribute to $\int_{-s}^s|R\cap(R-te)|\,dt$. If $l_{z,j}$ are their occupied lengths, this contribution is at least $\int\sum_j l_{z,j}^2\,dz$. The projection of the cube has uniformly bounded measure, and at most $C_n(1+s^{-1})$ intervals occur on each fiber. Cauchy--Schwarz therefore gives a lower bound $c_ns|R|^2$. Evenness yields $\int_0^s h(te)\,dt\ge c_n\eta s$. Since $h\le1$, choosing $a=c_n\eta/2$ (decreased to be below one) gives $\int_{as}^s h(te)\,dt\ge c_n\eta s/2$. Changing variables $t=s/u$ yields $\int_1^{1/a}h(se/u)\,du\ge c_n\eta/2$.

For any $x\in P$, average the allowable averages over $x+u(R-z)$, with $z$ uniform on $R$ and $u$ uniform in $[1,1/a]$. All these regions contain $x$ and are in the orbit. The resulting convolution kernel at displacement $v$ equals
\[
 \frac{1}{(1/a-1)|R|}\int_1^{1/a}u^{-n}h(v/u)\,du.
\]
By the previous bound this is bounded below by a positive constant depending only on $n,\eta$ for $|v|\le\sqrt n$ (including $v=0$). Thus $M_{\mathcal O(R)}f(x)\ge c_{n,\eta}\int_Pf$. Apply this to each homothetic copy of $P$ and undo the common affine map.
\end{proof}

\begin{corollary}[Stability under nonconvex replacement]\label{cor:replace}
Let $\mathcal P$ be a homothecy-invariant parallelepiped basis with a doubling native gauge and a full native endpoint. Replace each prototype $P$ by arbitrary bounded open subsets $R\subset P$ with $|R|\ge\eta|P|$, with at least one replacement for each prototype and uniform $\eta>0$. The resulting complete-orbit family is a native-certified density basis with comparable native halo. The same holds if each prototype $P=D(-1,1)^n$ is deformed to $ADB$ with $B\subset(-1,1)^n$ open of volume at least $\eta 2^n$, provided $\|D^{-1}AD\|_\infty,\|(D^{-1}AD)^{-1}\|_\infty\le L$ uniformly.
\end{corollary}
\begin{proof}
Theorem \ref{thm:fill} gives two-sided maximal comparison after taking orbit suprema. It gives native comparisons with fixed argument dilations, which are absorbed by doubling for large arguments and finiteness on bounded intervals. The full endpoint transfers. For the deformation, $ADB\subset LP$ and $|ADB|\ge\eta L^{-n}|P|$, so its filling fraction in $LP$ is at least $\eta L^{-2n}$. Apply the first assertion.
\end{proof}

\begin{proposition}[Remote-anchor rigidity]\label{prop:rigid}
Suppose every region $R$ in a density basis has an ellipsoid $P_R$ with $|R\cap P_R|\ge\eta|R|$ and $|P_R|\le A|R|$, with uniform positive $\eta,A$. Then $R\subset LP_R$ for a uniform $L$ depending only on $n,\eta,C_\B(\eta/2)$. In dimension one, a uniform bound on the number of connected components of the regions therefore implies native certification and $\Phi(t)\asymp t$.
\end{proposition}
\begin{proof}
Normalize $P_R$ to the unit ball by an affine transformation, which preserves all Tauberian constants. For $y\in R$, the regions $u+sR$, $|u|<1$, $1\le s\le2$, all have average of $\ind_{B(0,3)}$ at least $\eta$. By BF incidence their union contains the unit neighborhood of the segment $[y,2y]$, of volume at least $c_n|y|$. The Tauberian bound at $\eta/2$ gives a uniform bound on $|y|$. Undo normalization. The enclosing ellipsoid has volume at most $AL^n|R|$. In dimension one, if there are at most $N$ interval components, one has length at least $|R|/N$; the rigidity result gives a filled interval envelope. The upper comparison with the interval maximal operator gives weak $(1,1)$ and hence the assertion.
\end{proof}

These statements do not require a large convex set contained in $R$. For example, if $K\subset[0,1]^n$ is compact of positive volume and empty interior, its open neighborhoods $K_\epsilon$ are uniformly filled in cubes, although the maximal volume of a convex subset of $K_\epsilon$ tends to zero as $\epsilon\downarrow0$. Otherwise a Hausdorff limit of convex subsets of uniformly positive volume would be a positive-volume convex subset of $K$, contradicting empty interior. This illustrates a distinction between topological fragmentation and loss of affine filling.

\subsection{Coherent ordinal scale selection}
Fix a decomposition $\R^n=\prod_{i=1}^m\R^{d_i}$, and consider products of axis-parallel cubes in the blocks. Let $e_i(R)=\lfloor\log_2\ell_i(R)\rfloor$, where $\ell_i$ is the side length of block $i$. Say that the family has ordinal completeness if for each integer $L\ge1$ there are integers $b_{i,1}<\cdots<b_{i,L}$, such that every vector in $\{0,\ldots,L\}^m$ occurs as
\[
 k_i(R)=\#\{j:b_{i,j}<e_i(R)\}.
\]
The following direct binary construction gives simultaneous lower estimates on a range of thresholds. It is related to the crystal constructions for rare bases in \cite{hos}.
\begin{theorem}[Coherent block lower profiles]\label{thm:ordinal}
An ordinal-complete block family has native gauge comparable to $t(1+\logp t)^{m-1}$ and is native-certified. Moreover, for every $L$ there is one set $E_L$ of finite positive measure with
\begin{equation}\label{eq:coherent}
 |\{M_\B\ind_{E_L}>2^{-(k+n+1)}\}|\gtrsim |E_L|2^k(1+k)^{m-1}\quad(1\le k\le L).
\end{equation}
\end{theorem}
\begin{proof}
Take a finite set of realizing scale vectors, and a cube $Q=[0,2^H)^n$ containing the dyadic tilings of their rounded scales, with $H$ larger than all the selected positions and exponents. Binary positions may be negative, interpreted as fractional binary digits. In one scalar coordinate of each block require all its $L$ selected binary digits to be zero. Let $E_L$ be the resulting subset of $Q$, with $|E_L|=2^{-mL}|Q|$.

For a label $\mathbf j=(j_1,\ldots,j_m)$ with $\sum j_i=k$, take the product dyadic tiling corresponding to a realizing rounded exponent vector. Exactly $j_i$ of the selected digits vary within a dyadic block in coordinate $i$. Let $H_{\mathbf j}$ be the union of those tiles for which every fixed selected digit is zero. Then
\[
 |H_{\mathbf j}|=2^{-mL+k}|Q|,\qquad \avg_R\ind_{E_L}=2^{-k}
\]
on every such tile $R$. Each dyadic tile is contained in a translate of the actual available block rectangle of volume at most $2^n|R|$. Apart from boundaries this gives $H_{\mathbf j}\subset\{M_\B\ind_{E_L}>2^{-(k+n+1)}\}$. For two labels on the same slice the union of their sets of fixed digits gives
\[
 |H_{\mathbf j}\cap H_{\mathbf l}|=|H_{\mathbf j}|2^{-\|\mathbf j-\mathbf l\|_1/2}.
\]
The sum of these relative intersections over all $\mathbf l$ is at most $\sum_{z\in\mathbb Z^m}2^{-\|z\|_1/2}<\infty$. The Cauchy--Schwarz union estimate now gives the union volume at least a fixed multiple of the number of labels times $2^{-mL+k}|Q|$. For $k\le L$ the number is $\binom{k+m-1}{m-1}$. This proves \eqref{eq:coherent}. Taking $L$ arbitrarily large and using monotonicity gives the claimed native lower bound. The upper bound is the classical iterated cube maximal estimate, or the strong maximal theorem \cite{jmz} in its block version: composition of the $m$ block cube maximal operators gives weak $L(1+\log L)^{m-1}$. For completeness, this follows by iterating the weak $(1,1)$ distribution estimate after discarding inputs below half the threshold, and using layer cake at each step; the integral in a composition is bounded by $t\int_{1/2}^{2t}(1+\logp(2t/u))^a du/u\lesssim t(1+\logp t)^{a+1}$ for $t>1/4$. The boundary term has the same bound. This proves both the upper halo and the functional estimate.
\end{proof}

\begin{corollary}[Sparse independent block products]\label{cor:sparse}
Every two-block family consisting of full homothecy orbits of block rectangles with arbitrary unbounded eccentricity (unbounded above or with infimum zero) has ordinal completeness. An independent product of $k$ factors, each a cube family or a two-block family, of which $u$ have unbounded eccentricity and the others have uniformly bounded eccentricity in both directions, is native-certified with gauge comparable to $t(1+\logp t)^{k+u-1}$. All uniformly filled nonconvex replacements and the controlled affine deformations of Corollary \ref{cor:replace} inherit the same estimate.
\end{corollary}
\begin{proof}
Exchange the blocks if necessary to make the ratios unbounded above. For each $L$ select ratios $\rho_0,\ldots,\rho_L$ whose integer logarithms $b_i$ are spaced by more than $L+1$. The available rectangles with side lengths $2^j$ and $2^j\rho_i$ have rounded exponents $(j,b_i+j)$, $0\le i,j\le L$. Choose digit positions $0,\ldots,L-1$ in the first block and $b_0+L,\ldots,b_{L-1}+L$ in the second. Their labels are $(j,i)$. Independent products concatenate these ordinal grids. For every bounded-eccentricity factor, enclose each rectangle in an isotropic cube with a uniform volume ratio. Taking products of those envelopes with the other factors gives a uniformly filled block envelope family with one effective block for each bounded factor and two for each unbounded factor. The independent dilations give all cube scales for the bounded factors. By Theorem \ref{thm:fill} on the full product regions, the envelope and original family are maximal-equivalent. Theorem \ref{thm:ordinal} and Corollary \ref{cor:replace} finish the proof.
\end{proof}

In dimension two, for instance, rectangles of length $\rho$ and width one may be rotated through arbitrary angles $|\theta|\le K/\rho$ and perforated by arbitrary open deletions that retain a uniform positive fraction of their areas. Conjugation of the rotation by $\operatorname{diag}(\rho,1)$ bounds the matrix and its inverse in the normalized geometry. Thus the preceding corollary applies even with infinitely many varying orientations. It does not cover arbitrary direction sets.

\section{Interdimensional reconstruction}
We give a transfer theorem under a slightly more general hypothesis than pure power growth. This makes explicit the distinction between the critical linear endpoint and gauges that grow faster than a fixed power of exponent one.
\begin{definition}[Lower power type]\label{def:lower}
A gauge $G$ has lower power type $p_0>1$ above one if some $c>0$ satisfies
\[
 G(vt)\ge c v^{p_0}G(t)\qquad(v\ge1,\ t\ge1).
\]
\end{definition}
Let $\Q_k$ be the ordinary axis-parallel cube basis on $\R^k$ and let $\B\otimes\Q_k$ contain all products $R\times S$, with independent choices of $R\in\B$ and $S\in\Q_k$. This is again a homothecy-invariant BF family.
\begin{theorem}[Dimensional lifting of native gauges]\label{thm:lift}
Suppose $\Phi=\Phi_\B$ is doubling and has lower power type $p_0>1$ above one. Then
\[
 \Phi_{\B\otimes\Q_k}(t)\asymp\Phi(t)\quad(t\ge0).
\]
Furthermore, the lifted basis is native-certified if and only if $\B$ is. In particular these conclusions hold for $\Phi(t)\asymp t^p(1+\logp t)^a$ for $t\ge1$, $p>1$, $a\ge0$.
\end{theorem}
\begin{proof}
Write $M_x$ and $M_y$ for the basis and cube operators acting in the corresponding variable groups. Product averages give $M_{\B\otimes\Q_k}\le M_xM_y$. For a testing set $E$ put $h=M_y\ind_E$. Then $0\le h\le1$ and $|\{h>u\}|\le C_k|E|/u$. Decompose $h$ into bands $h_j=h\ind_{\{2^{-j-1}<h\le2^{-j}\}}$, $j\ge0$. Choose $0<\gamma<1-1/p_0$ and thresholds $\lambda_j=b\alpha 2^{-\gamma j}$ with $b>0$ chosen so that $\sum_j\lambda_j=\alpha$. If $M_xh>\alpha$ some $M_xh_j>\lambda_j$. By Fubini and restricted testing, the measure of this event is at most
\[
 C_k 2^{j+1}|E|\,\Phi\bigl(b^{-1}\alpha^{-1}2^{-(1-\gamma)j}\bigr)
\]
when the argument exceeds one, and is zero otherwise (since $M_xh_j\le2^{-j}$). For the nonzero terms, the lower power type and doubling bound their gauge factor by $C\Phi(1/\alpha)2^{-p_0(1-\gamma)j}$, using $b^{-1}/\alpha$ as the larger argument. Summing proves the restricted upper estimate. Testing on $E_0\times(0,1)^k$ gives the lower bound, since product maximal averages factor and the cube maximal function of the second indicator is one on the cube.

For the functional assertion, use the comparable convex representative $G=G_\Phi$ from \eqref{eq:convex}. It is doubling and has lower power type above one. We need a slight modification at zero, because the native gauge is linear there and the cube maximal operator is not strongly bounded on $L^1$. Let $\widehat G(t)=G(t)$ for $t\ge1$ and $\widehat G(t)=G(1)t^{p_0}$ for $0\le t<1$. This increasing continuous function (convexity is not needed here) has a global lower power type and is doubling. It is comparable to $G$ on $[1/2,\infty)$, and $\widehat G\lesssim G$ everywhere. The ordinary cube maximal operator satisfies
\begin{equation}\label{eq:strongorlicz}
 \int \widehat G(M_y f)\lesssim \int\widehat G(|f|).
\end{equation}
Indeed, truncate inputs below half the threshold in the weak $(1,1)$ estimate and integrate against $d\widehat G(t)$. Tonelli bounds the left by $C\int |f|\int_0^{2|f|}t^{-1}d\widehat G(t)$. Integration by parts, the global lower power type and doubling give $\int_0^a t^{-1}d\widehat G(t)\lesssim\widehat G(a)/a$, including the vanishing boundary term at zero. This proves \eqref{eq:strongorlicz}.

If $\B$ is certified, Theorem \ref{thm:alternative} supplies its weak $G$ estimate. For $M_xM_yf>\lambda$, discard the part of $M_y f$ below $\lambda/2$ before applying the weak $G$ estimate at $\lambda/2$. Since $G$ and $\widehat G$ are comparable on $[1,\infty)$, doubling and \eqref{eq:strongorlicz} give
\[
 |\{M_xM_yf>\lambda\}|\lesssim\int\widehat G(M_y f/\lambda)\lesssim\int G(|f|/\lambda).
\]
This yields native certification in the product. Conversely, testing its full weak estimate on $f_0(x)\ind_{(0,1)^k}(y)$ gives the full weak native estimate for $\B$; Theorem \ref{thm:alternative} concludes.
\end{proof}

\begin{remark}
The lower-power restriction is essential to this argument. At the linear endpoint the independent product of two interval bases already produces an additional logarithm. The transfer theorem is not a claim that arbitrary native gauges are preserved under adding independent cube variables.
\end{remark}

\section{Analytic inner exhaustion and a conditional extension of Goel's theorem}
This section provides a transfer that does not require any estimates on the microscopic structure of the planar regions. In particular it avoids choosing an inner approximation that must preserve all critical spatial bands simultaneously.
\begin{lemma}[Analytic inner exhaustion]\label{lem:analytic}
Let $G\subset\R^2$ be a bounded simply connected domain, and $S$ an open cube in $\R^k$, $k\ge1$. There is an increasing sequence of bounded open topological balls $V_j\Subset G\times S$ with real-analytic boundaries and union $G\times S$.
\end{lemma}
\begin{proof}
By the Riemann mapping theorem, there is a conformal bijection $\psi:\mathbb D\to G$, where $\mathbb D$ is the unit disc. It is a real-analytic diffeomorphism on the interior. Together with an affine bijection of $(-1,1)^k$ onto $S$, it defines a real-analytic diffeomorphism $\Psi:\mathbb D\times(-1,1)^k\to G\times S$. Take $s_j\uparrow1$ with $0<s_j<1$ and define
\[
 D_j=\left\{(z,y): |z|^{2j}+\sum_{i=1}^k y_i^{2j}<s_j^{2j}\right\}.
\]
Equivalently, $D_j$ is the ball of radius $s_j$ in the $\ell^{2j}$ norm of the vector $(|z|,|y_1|,\ldots,|y_k|)$. These norms decrease with $j$, so the domains are increasing. They are relatively compact in the product, exhaust it, and have nonsingular polynomial level boundaries: the gradient can vanish only at the origin, which is not on the positive level. Each is radially homeomorphic to the Euclidean ball. Their images $V_j=\Psi(D_j)$ have the required properties; analyticity on a neighborhood of each compact closure suffices for the analytic hypersurface assertion.
\end{proof}

\begin{theorem}[Exact lower transfer through inner exhaustion]\label{thm:inner}
Let $\B$ be any homothecy-invariant BF family generated by a countable collection of bounded simply connected planar domains. For $k\ge1$, put $\mathcal P=\B\otimes\Q_k$. There is a countably generated homothecy-invariant BF family $\mathcal V$ in $\R^{2+k}$ with real-analytic topological-ball prototypes such that for every nonnegative locally integrable $f$, every $x$ and every $\delta>0$,
\begin{align}
 M_{\mathcal P}f(x)&\le M_{\mathcal V}f(x)\le2M_{\mathcal P}f(x),\label{eq:innermax}\\
 M_{\mathcal P,\delta}f(x)&\le M_{\mathcal V,\delta}f(x)\le2M_{\mathcal P,2\delta}f(x).
 \label{eq:innertrunc}
\end{align}
For the truncated upper inequality the exhaustion may be chosen so that all retained inner prototypes have diameter at least half their product prototype's diameter.
\end{theorem}
\begin{proof}
Let $G_m$ be the planar prototypes. A countable family of product prototypes sufficient for all product averages is $P_{m,r}=G_m\times(0,r)^k$, with $r>0$ rational, and their complete homothecy orbits. Indeed, any product of an orbit copy of $G_m$ and a cube is approximated from larger transverse cubes whose relative side length is rational and tends to the desired ratio, keeping the planar copy unchanged. For a region containing $x$, openness and strict diameter cutoffs allow these approximations with the same anchor and within the same cutoff. Their averages of locally integrable $f$ converge by absolute continuity on a bounded containing set. Hence the maximal operators, including the strict diameter truncations, coincide with those of the countable orbit family.

For each $P_{m,r}$ choose the exhaustion of Lemma \ref{lem:analytic}. Discard a finite initial segment until every retained member $V_{m,r,j}$ has volume at least $|P_{m,r}|/2$ and diameter at least $\diam(P_{m,r})/2$; both follow from increasing exhaustion. Let $\mathcal V$ consist of all homothetic copies of these remaining inner sets. The upper comparison is containment and volume comparison. For the truncated version, the containing product copy has diameter at most twice the inner diameter. For the reverse inequality, fix any product prototype copy containing $x$. The increasing inner copies exhaust it, so eventually they contain $x$, and their averages converge to the product average. Each has diameter no larger than the product diameter. Taking suprema, and then using rational product approximation, proves both lower bounds.
\end{proof}

\begin{corollary}[Native and differentiation consequences]\label{cor:inner}
If $\Phi_\B$ is doubling with lower power type $p_0>1$ above one, then $\mathcal V$ of Theorem \ref{thm:inner} is a density basis, $\Phi_\mathcal V\asymp\Phi_\B$, and $\mathcal V$ is native-certified exactly when $\B$ is. Any nonnegative $f$ whose shrinking product averages have infinite upper limit also has this property for $\mathcal V$.
\end{corollary}
\begin{proof}
Theorem \ref{thm:lift} and \eqref{eq:innermax} give the halo and full weak estimate comparisons. Use Theorem \ref{thm:alternative} for certification. The lower bound in \eqref{eq:innertrunc} transfers infinite upper limits directly.
\end{proof}

\begin{theorem}[Conditional analytic-ball extension of the proposed disproof]\label{thm:goel}
Assume the planar conclusion of Goel's Theorem 1.1 in \cite{goel} for a fixed $p>1$. Then for every $n\ge3$ there exists a countably generated homothecy-invariant BF density basis on $\R^n$ with bounded real-analytic topological-ball prototypes, native gauge $\Phi(t)\asymp t^p$ for $t\ge1$, and exact largest differentiated rearrangement-invariant class $L^{p,1}$ on $(0,1)^n$. In particular it fails the native differentiation endpoint. More precisely, every integrable nonnegative decreasing rearrangement outside $L^{p,1}(0,1)$ has an equimeasurable realization on $(0,1)^n$ with infinite upper limit of shrinking averages almost everywhere.
\end{theorem}
\begin{proof}
Let $\B$ be the planar basis supplied by the hypothesis, and take $k=n-2$. Theorems \ref{thm:lift} and \ref{thm:inner} supply $\mathcal V$ with the indicated geometry, density and native growth. Restricted weak $(p,p)$ gives differentiation of $L^{p,1}$: for nonnegative $f$ and finite-measure $A$, integrating the restricted bound over $A$ gives $\int_A M\ind_E\lesssim |A|^{1-1/p}|E|^{1/p}$. Layer cake then gives $\int_A Mf\lesssim |A|^{1-1/p}\int_0^\infty |\{f>t\}|^{1/p}dt$. This is weak $L^p$ control by the $L^{p,1}$ norm. Truncation and approximation by bounded continuous functions in that norm give differentiation.

Now fix any decreasing integrable rearrangement $h$ outside $L^{p,1}(0,1)$. The assumed planar theorem gives a nonnegative $f_0$ on $(0,1)^2$ with exactly this distribution and divergent shrinking averages almost everywhere. Extend by zero and put $f(x,y)=f_0(x)\ind_{(0,1)^k}(y)$. The transverse cube has volume one, so $f$ has exactly the distribution of $h$ on the higher-dimensional unit cube. For almost every $x$ and every interior $y$, choose planar witnessing regions $R_j\ni x$ with diameters tending to zero and averages tending to infinity, and cubes $S_j\ni y$ contained in $(0,1)^k$ with diameters tending to zero. The product averages are exactly those of $f_0$. Equation \eqref{eq:innertrunc} transfers their divergence to $\mathcal V$. This establishes the claimed sharp rearrangement threshold. Choosing $h$ in $L^p\setminus L^{p,1}$ gives a compactly supported native counterexample.
\end{proof}

\begin{remark}[Relation to the source manuscript]
Goel states the higher-dimensional analytic-ball conclusion as Conjecture 11.3 in the supplied v1.01 source. Theorem \ref{thm:goel} derives it from the planar theorem using a different construction: countable rational product orbits and analytic inner exhaustion. There is no need to extend the parity-coupled random construction to higher dimension, or to check the separate bands in the analytic approximation. The implication is rigorous under its stated hypothesis; it is not an independent verification of the planar theorem. For the unrestricted higher-dimensional conclusion even the analytic inner exhaustion is unnecessary: a one-dimensional power-halo counterexample lifts by Theorem \ref{thm:lift}. A single low-dimensional counterexample already negates the universal conjecture; the lifting proves the stronger dimension-by-dimension statement.
\end{remark}

\section{Adaptive classification and outstanding questions}
The preceding results organize the native endpoint into two stages. First, indicator testing establishes density admissibility and a native concentration envelope. Second, complementary energy detects whether the full native endpoint follows. In the doubling regime, one may search over actual probability mixtures on increasingly large finite configurations; at critical powers the finite-stage debt provides an explicit monotone objective. Boundedness of the objective gives a certificate, and unboundedness, when established, gives an obstruction. A failed numerical or coarse upper estimate is not itself evidence of failure of the true minimum.

On the geometric side, uniform filling and coherent ordinal scale selection provide sufficient structural conditions. The remote-anchor estimate in Proposition \ref{prop:rigid} rules out some diffuse geometries with concentrated cores. Neither result forces arbitrary density bases into these classes. The analytic inner-exhaustion transfer shows in the opposite direction that improving the topology and boundary regularity need not repair a native endpoint failure.

The following questions remain outside the results of this article.
\begin{enumerate}
\item Can convexity or a weaker quantitative geometric condition force the complementary-energy bound in Theorem \ref{thm:alternative} at the native gauge?
\item Which homothecy-invariant BF density bases have a non-doubling native halo? Theorem \ref{thm:alternative} is an obstruction, not a realization theorem.
\item For logarithmic native growth, can one replace the integrated envelope in Theorem \ref{thm:envelope}, which generally pays one extra logarithm, by a sharper simultaneous certificate? The answer must use more geometry than the layer-cake integration alone.
\item Can the class of ordinal-rich bases be expanded to coupled anisotropies and general variable directions with sharp native estimates?
\end{enumerate}
The adaptive programme should allow either a positive certificate or a genuine counterexample, rather than impose an affirmative conclusion in advance. Its central mathematical task is to identify which geometric hypotheses make the exact finite-configuration criterion uniformly feasible. This task persists regardless of the eventual independent verification of the recent claimed disproof.

\section{Countable coding and the logical scope of the conjecture}
The countable reduction in Lemma \ref{lem:countable} and the endpoint characterization in Theorem \ref{thm:alternative} also have a foundational consequence. Here we consider the original statement for bounded open regions; we do not consider arbitrary nonmeasurable averaging regions or externally specified observation points.

\begin{theorem}[A projective complexity bound]\label{thm:logic}
Over ZFC, the universal native differentiation assertion for homothecy-invariant BF density bases of bounded open regions in finite-dimensional Euclidean spaces is equivalent to a $\Pi^1_1$ sentence of second-order arithmetic. In particular its truth is invariant under set forcing.
\end{theorem}
\begin{proof}
By Lemma \ref{lem:countable}, it suffices to consider countably generated bases. Code the dimension and the sequence of bounded nonempty open prototypes by one subset of $\mathbb N$, using enumerations of rational open boxes. The nonemptiness and boundedness conditions on each prototype are arithmetical in the code. Such a code specifies a complete homothecy-invariant BF family. Rational homotheties suffice for all maximal tests, again by Lemma \ref{lem:countable}.

For rational $0<\alpha<1$, the Tauberian constant is the supremum of
\[
 \frac{|\bigcup_{i=1}^N R_i|}{|E|}
\]
over finite configurations of rational orbit copies whose averages of $\ind_E$ exceed $\alpha$, with $E$ a finite union of rational boxes of positive measure. To justify the reduction, start with any measurable testing set and a finite union of strictly activating regions. Approximate the regions by rational homothetic copies in measure, then approximate the testing set in measure by a finite union of rational boxes. The strict inequalities and a strict lower bound on the union-to-test ratio persist. Exhausting the halo proves the equality. All volumes here are arithmetically approximable relative to the code: the volume of a coded bounded open set is the supremum of the computable rational volumes of its finite box unions. The same applies to finite unions and intersections; boundaries of rational boxes have measure zero. Consequently, comparisons of the Tauberian supremum to rational numbers, and finiteness of the supremum, are arithmetical predicates in the code. Density admissibility is then a condition quantifying only over rational thresholds and natural-number bounds.

The doubling condition is arithmetical as well: it suffices to check $\Phi(2t)\le D\Phi(t)$ for positive rational $t$, using left continuity on $(1,\infty)$ and the explicit definition at and below one. To express the remaining endpoint condition, use the equivalent weak native inequality at threshold one, as furnished by Theorems \ref{thm:energy} and \ref{thm:alternative}. It suffices to test bounded nonnegative rational-valued simple functions supported in finite unions of rational boxes, and finite strictly activating configurations of rational orbit copies. Indeed, any violation of a uniform inequality is witnessed by finitely many activating regions with strict inequalities and a strict cost-to-union violation. Truncate the input in magnitude and support and round its values down to finitely many rational values; by monotone convergence the violation persists for a sufficiently fine truncation. Approximate the finitely many level sets in measure by a rational-box partition, keeping the same values, so that both the integrals over the finite regions and the native cost converge. Approximate the regions by rational homotheties as above. For each such test the native cost is a finite sum of rational volumes times $\Phi$ at rational arguments, and comparisons with the union volume are arithmetical in the code. The weak estimate at threshold one therefore has an arithmetical expression, including the existential integer bound on its constant. By homogeneity it implies the weak estimate at every positive threshold in its normalized form.

Thus the statement that every valid density-basis code is doubling and satisfies the required weak estimate is a universal quantification over subsets of $\mathbb N$ of an arithmetical formula. By the cited equivalences it is the native differentiation assertion. This is a $\Pi^1_1$ formulation, and Shoenfield's absoluteness theorem (see \cite{jech}) applies to the same sentence in a set-forcing extension.
\end{proof}

This gives an upper bound on descriptive complexity, not a completeness classification or a reverse-mathematical equivalence over a specified weak subsystem. Forcing absoluteness rules out changing the truth of this assertion by ordinary set forcing; it does not imply ZFC provability or rule out proof-theoretic independence. If an actual ZFC disproof of the conjecture is verified, independence of this particular assertion is excluded for the usual reason. No independence result is claimed here.

\section*{Scope of the present contribution}
The manuscript \cite{goel} explicitly addresses fixed-power counterexamples in dimensions one and two, their restricted estimates, and the exact Lorentz threshold. Those are not claimed here as independent results. Its remote-anchor example and its critical prefix construction are not reproduced as new counterexamples. The present work develops general native criteria, simultaneous mixture and overflow identities, a Baire-category alternative, stability for nonconvex uniformly filled models, coherent scale profiles, dimensional and analytic-exhaustion transfer, and a countable coding consequence. The higher-dimensional analytic-ball statement is explicitly mentioned as a conjecture in \cite{goel}; it is the conditional deduction and its proof, not the question itself, that extend that manuscript. Some of the other statements follow from classical minimax, differentiation, rearrangement, and rare-basis techniques. An exhaustive priority review beyond the supplied manuscript and cited literature has not been completed. No claim is made to settle the convex or logarithmic cases, to exhibit a non-doubling density basis, or to verify Goel's probabilistic construction.

\section*{Acknowledgments}
The author conceived the research and devised its mathematical
framework. AI tools were used to assist with mathematical
deductions and manuscript preparation.

\end{document}